\documentclass[12pt,a4paper]{article}
\usepackage[T1]{fontenc}
\usepackage{amsmath,amssymb,amsthm}
\usepackage{mathptmx,tgtermes,microtype}
\usepackage[margin=27mm,footskip=11mm]{geometry}
\usepackage{titlesec,needspace}
\usepackage{tikz}
\usepackage[font=small,labelfont=bf]{caption}
\usepackage[section]{placeins}
\usepackage[hidelinks]{hyperref}
\hypersetup{pdftitle={A two-fifths bound for cubic vertices in minimal bricks},
  pdfsubject={Perfect matchings and vertex degrees}}
\titleformat{\section}{\large\bfseries}{\thesection}{.65em}{}
\titlespacing*{\section}{0pt}{2.2ex plus .5ex minus .2ex}{1.2ex}
\newtheoremstyle{paper}{8pt plus 1pt minus 1pt}{7pt plus 1pt minus 1pt}
  {\itshape}{}{\bfseries}{.}{.5em}{}
\theoremstyle{paper}
\newtheorem{thm}{Theorem}[section]
\newtheorem{lem}[thm]{Lemma}
\newtheorem{conj}[thm]{Conjecture}
\newcommand{\sourceof}[1]{\textnormal{\cite{#1}}\nobreakspace}
\newcommand{\doi}[2]{\href{https://doi.org/#1}{#2}}
\newcommand{\CC}{\mathcal C}
\newcommand{\cA}{\mathcal A}
\newcommand{\FF}{\mathcal F}
\tikzset{graph/.style={line width=.55pt,font=\small,>=latex},
  vertex/.style={circle,draw,fill=white,inner sep=0pt,minimum size=4.8pt,line width=.65pt},
  set/.style={line width=.48pt,dash pattern=on 2.4pt off 1.8pt}}
\makeatletter
\renewcommand{\@maketitle}{%
  \begingroup
    \centering
    {\LARGE\@title\par}%
    \ifx\@author\@empty\else
      \vskip .8em
      {\large\lineskip .5em\relax
       \begin{tabular}[t]{c}\@author\end{tabular}\par}%
    \fi
  \endgroup}
\makeatother
\title{A proof of the Norine-Thomas conjecture\\ on minimal bricks\footnote{Research supported by the National Natural Science Foundation of
China (Grant No.\ 12671408).}}

\author{Xing Feng\thanks{E-mail address:
qyfengxing@163.com.}\\
School of Science, Jimei University, Xiamen 361021, China\\
}

\date{}

\begin{document}
\maketitle

\begin{abstract}
A $3$-connected graph is a brick if the deletion of any two distinct
vertices leaves a graph with a perfect matching. A brick $G$ is
minimal if $G-e$ is not a brick for any edge $e$ of $G$. Norine and Thomas
[Minimal bricks, J. Combin. Theory, Ser. B, 96 (2006), 505-513] proved
that each minimal brick contains at least three vertices of degree three
and made a stronger conjecture: there exists $\alpha>0$ such that every
minimal brick $G$ has at least $\alpha|V(G)|$ cubic vertices. We
confirm this conjecture by proving that every minimal brick on $n$ vertices
has at least $2n/5$ vertices of degree three.
\end{abstract}


\section{Introduction}

All graphs considered in this paper are finite, simple and undirected.
We follow Bondy and Murty~\cite{BM08} and Lov\'asz and Plummer~\cite{LP}
for terminology and notation. A vertex $v$ of $G$ is \emph{cubic} if
its degree $d_G(v)$ is three. For $A\subseteq V(G)$, let $G[A]$ be the subgraph induced
by $A$ and $G-A=G[V(G)\setminus A]$. Let $N_G(A)$ be the set of
vertices outside $A$ having a neighbor in $A$, and $\partial_G(A)$ the
set of edges with exactly one end in $A$.

A \emph{perfect matching} is a set of edges such that each vertex
is incident with exactly one of them. A graph is \emph{matchable}
if it has a perfect matching and \emph{bicritical} if it has at least
two vertices and deleting any two distinct vertices leaves a matchable
graph. A graph $G$ is \emph{$3$-connected} if it has at least four
vertices and $G-A$ is connected whenever $|A|\le2$.

A \emph{brick} is a $3$-connected bicritical graph. A brick $G$ is
\emph{minimal} if $G-e$ is not a brick for any $e\in E(G)$.

As noted by Norine and Thomas~\cite[Section~5]{NT06}, de Carvalho,
Lucchesi and Murty~\cite{CLM0630} proved that each minimal brick has
a cubic vertex, as conjectured by Lov\'asz. Norine and Thomas~\cite{NT06}
proved that every minimal brick has at least three cubic vertices and
made the following conjecture.

\begin{conj}\label{conj:num-cubic}
\sourceof{NT06}There exists a constant $\alpha>0$ such that every
minimal brick $G$ has at least $\alpha |V(G)|$ cubic vertices.
\end{conj}

Lin, Zhang and Lu~\cite{LZL} proved that every minimal brick has at
least four cubic vertices. He and Lu~\cite{hl} proved that each
solid minimal brick on $n$ vertices has at least $2n/5$ cubic
vertices. Chen and Ma~\cite{CM26} proved that every claw-free
minimal brick of order $n$ has at least $4n/5$ cubic vertices and
that this bound is sharp. Bruhn and Stein~\cite{BS1419} showed that
each minimal brick on $n$ vertices has at least $n/9$ vertices of
degree at most four. Feng~\cite{F2522} proved Conjecture~\ref{conj:num-cubic}
for minimal bricks of average degree at least $23/5$ and
showed that every minimal brick of order $n$ has more than $n/5$
vertices of degree at most four.

In this paper, we confirm the Norine--Thomas conjecture for all
minimal bricks.

\begin{thm}\label{main}
Every minimal brick on $n$ vertices has at least $2n/5$ cubic vertices.
\end{thm}

Let $G$ be a minimal brick of order $n$, $S$ the set of its cubic
vertices, $n_3=|S|$ and $F=G-S$. We shall prove that
\begin{equation}\label{target}
 |E(F)|\le |V(F)|.
\end{equation}
Every vertex of $F$ has degree at least four in $G$ by $3$-connectivity.
Each edge of $\partial_G(S)$ has one end in $S$ and one in $V(F)$,
and each edge of $F$ is counted twice in the degree sum over $V(F)$.
Hence
\[
 3n_3\ge |\partial_G(S)|=\sum_{v\in V(F)}d_G(v)-2|E(F)|
 \ge 4(n-n_3)-2|E(F)|.
\]
Since $|V(F)|=n-n_3$,~\eqref{target} gives $3n_3\ge2(n-n_3)$ and
hence $n_3\ge2n/5$.

In Section~\ref{sec:choice} we show how to choose distinct ends for
edges $e$ for which $G-e$ is $3$-connected but not bicritical. We
can avoid a prescribed triangle containing none of the given edges.
We use this fact in Section~\ref{sec:proof} to prove~\eqref{target}.

\section{Barriers of \texorpdfstring{$G-e$}{G-e}}\label{sec:barriers}

We identify a component with its vertex set. A component of odd
order is called an \emph{odd component}. Let $o(H)$ be the number
of odd components of $H$.
A set $B$ of vertices of a matchable graph $H$ is a \emph{barrier}
if $o(H-B)=|B|$. It is \emph{nontrivial} if $|B|\ge2$ and
\emph{maximal} if no barrier properly contains it. A graph $H$ of
positive order is \emph{factor-critical} if $H-v$ is matchable
for every $v\in V(H)$.

\begin{thm}\label{barrier}
\sourceof{LM}Let $H$ be a matchable graph. Then $o(H-B)\le |B|$
for every $B\subseteq V(H)$. For distinct vertices $u,v$ of $H$,
$H-u-v$ is not matchable if and only if some barrier of $H$ contains
$u$ and $v$. If $B$ is a maximal barrier, every component of $H-B$
is factor-critical.
\end{thm}

\begin{lem}\label{factor}
\sourceof{LP,LM}A factor-critical graph has no cut edge. A bipartite
factor-critical graph has just one vertex.
\end{lem}

If $H$ is $3$-connected and $\varnothing\ne A\subseteq V(H)$, then
$|N_H(A)|\ge3$ provided at least three vertices lie outside $A$.
Otherwise deleting $N_H(A)$ would disconnect $H$.

Throughout this section and the next, $G$ is a brick. Let
$B\subseteq V(G)$ with $|B|\ge2$ and let $u,v$ be distinct vertices
of $B$. Since $G-u-v$ is matchable, Theorem~\ref{barrier} gives
\begin{equation}\label{odd}
 o(G-B)=o\big((G-u-v)-(B\setminus\{u,v\})\big)\le |B|-2.
\end{equation}
Suppose that $G[A]$ consists of $k\ge1$ odd components and that
at least two vertices lie outside $A$. If $|N_G(A)|\le1$, then
$G-N_G(A)$ is disconnected, contrary to the $3$-connectivity of $G$.
Since $G-N_G(A)$ has no edge leaving $A$, every component of $G[A]$
is a component of $G-N_G(A)$. By~\eqref{odd} with $B=N_G(A)$,
\begin{equation}\label{neighbors}
 k\le o(G-N_G(A))\le |N_G(A)|-2.
\end{equation}

Let $E_0\subseteq E(G)$ be such that $G-e$ is $3$-connected but
not bicritical for each $e\in E_0$. For $e=xy\in E_0$, choose a
neighbor $z\ne y$ of $x$, which exists since $d_G(x)\ge3$.
A perfect matching of $G-x-z$ together with $xz$ is a perfect
matching of $G-e$. Since $G-e$ is not bicritical, $(G-e)-u-v$
has no perfect matching for some distinct vertices $u,v$. By
Theorem~\ref{barrier}, $G-e$ has a barrier containing $u,v$.

For each such $e$, extend this barrier to a maximal barrier $B_e$.
Let $\CC_e$ denote the set of components of $(G-e)-B_e$, and let
$\CC_e^0$ consist of the members of $\CC_e$ containing neither end of $e$.

\begin{lem}\label{components}
For each $e=xy\in E_0$, $|\CC_e|=|B_e|\ge3$ and each member of
$\CC_e$ induces a factor-critical subgraph of $G$. The edge $e$ is
the only edge of $G$ joining distinct members of $\CC_e$. Every
vertex of $B_e$ has a neighbor in a member of $\CC_e^0$.
\end{lem}
\begin{proof}
By Theorem~\ref{barrier}, each component of $(G-e)-B_e$ is
factor-critical and hence has odd order. As $B_e$ is a nontrivial
barrier, $|\CC_e|=o((G-e)-B_e)=|B_e|\ge2$. Deleting $B_e$ therefore
disconnects $G-e$, so $|B_e|\ge3$ by $3$-connectivity.

By~\eqref{odd}, $o(G-B_e)\le |B_e|-2$. If $e$ had an end in $B_e$
or both ends in the same member of $\CC_e$, the graphs $G-B_e$ and
$(G-e)-B_e$ would have the same components. Thus $x,y$ belong to
distinct members of $\CC_e$.
In particular, $G[C]=(G-e)[C]$ for every $C\in\CC_e$, and $e$ is
the only edge of $G$ joining two distinct members of $\CC_e$.

Let $w\in B_e$ be arbitrary. Recall that $|B_e|\ge3$. Thus we may
choose two distinct vertices $u,v\in B_e\setminus\{w\}$. Let $M$
be a perfect matching of $G-u-v$. For each $C\in\CC_e^0$ choose an
edge of $M$ leaving $C$, which exists since $|C|$ is odd. Its other
end is in $B_e\setminus\{u,v\}$, since no edge joins $C$ to another
member of $\CC_e$. The $|\CC_e^0|=|B_e|-2$ edges so chosen have
distinct ends in $B_e\setminus\{u,v\}$ and hence cover this set,
including $w$.
\end{proof}

For $e=xy\in E_0$, we denote by $X$ and $Y$ the members of $\CC_e$
containing $x$ and $y$, respectively. Thus $\CC_e^0=\CC_e\setminus\{X,Y\}$.

\section{Choosing distinct ends}\label{sec:choice}

Let $T$ be empty or the vertex set of a triangle containing no edge
of $E_0$. We wish to choose distinct ends outside $T$ for the edges
of $E_0$. For $e=xy\in E_0$, we associate $X$ with the pair $(e,x)$
and $Y$ with $(e,y)$. Let $\mathcal P$ consist of all pairs $(e,x)$
such that $X\cap T=\varnothing$ and $G-X$ is nonbipartite.

For each $e=xy\in E_0$, at least one of $(e,x),(e,y)$ belongs to
$\mathcal P$. Suppose first that $T\ne\varnothing$. If $T$ contained
a vertex of $X$ and one of $Y$, the edge joining them would be $e$
by Lemma~\ref{components}, contrary to the choice of $T$. Thus we
may assume $X\cap T=\varnothing$. Then $G-X$ contains the triangle
on $T$, so $(e,x)\in\mathcal P$.

Suppose now that $T=\varnothing$. If one of $X,Y$ has just one
vertex, say $X=\{x\}$, then $G-x$ is factor-critical since $G-x-v$
has a perfect matching for every $v\ne x$. As $G-x$ has at least
three vertices, it is nonbipartite by Lemma~\ref{factor}. If both
$X,Y$ have more than one vertex, $G[Y]$ is factor-critical by
Lemma~\ref{components} and nonbipartite by Lemma~\ref{factor}.
Thus $G-X$ contains the nonbipartite graph $G[Y]$.
In either case $(e,x)\in\mathcal P$.

If $(e,x)\in\mathcal P$ and the component $X'$ associated with a
pair $(e',x')$ is contained in $X$, then $(e',x')\in\mathcal P$,
since $X'\cap T=\varnothing$ and $G-X'$ contains $G-X$.

For $e_i=x_iy_i\in E_0$, we write $B_i,\CC_i,\CC_i^0$ for
$B_{e_i},\CC_{e_i},\CC_{e_i}^0$, respectively. Let $X_i,Y_i$ be the
members of $\CC_i$ containing $x_i,y_i$, respectively.
In the next two lemmas we consider two distinct edges $e_1,e_2$ with
\begin{equation}\label{cross}
 x_1\in X_2\qquad\text{and}\qquad x_2\in X_1,
\end{equation}
that is, $\{x_1,x_2\}\subseteq X_1\cap X_2$. We allow $x_1=x_2$.
Let $\{i,j\}=\{1,2\}$. Since $e_i$ is an edge
of $G-e_j$ with $x_i\in X_j$, we have
\begin{equation}\label{loc}
 y_i\in X_j\cup B_j.
\end{equation}
Otherwise $e_i$ would join distinct components of $(G-e_j)-B_j$.

Let $C\in\CC_i$ be disjoint from $B_j$. By Lemma~\ref{components},
$G[C]$ is factor-critical, so it has no cut edge by Lemma~\ref{factor}.
Thus $(G-e_j)[C]$ is connected. Since none of its vertices belongs
to $B_j$, $C$ lies in a unique member of $\CC_j$. If $C=X_i$, this
member is $X_j$ by~\eqref{cross}. If $C=Y_i$, then $y_i\notin B_j$,
so $y_i\in X_j$ by~\eqref{loc} and again $C\subseteq X_j$.

Let $\cA_i$ be the set of all $C\in\CC_i$ with $C\cap B_j\ne\varnothing$.
For $C\in\cA_i$, let $r(C)$ be the number of members of $\CC_j^0$
contained in $C$, and let $U(C)$ be their union. Define
\[
 h(C)=|C\cap B_j|-1-r(C),\qquad p=|B_1\cap B_2|,\qquad
 c=|\CC_1^0\cap\CC_2^0|.
\]
Let $q_i$ be the number of sets among $X_i,Y_i$ disjoint from $B_j$,
and let $q=q_1+q_2$.

\begin{lem}\label{count}
Suppose that~\eqref{cross} holds. For each ordering $i,j$ of $1,2$,
at most one of $X_i\cap B_j$ and $Y_j\cap B_i$ is empty.
Furthermore, $q\le2$, $c=0$, $p\le1$ and
\begin{equation}\label{sum}
 h(C)\ge0\quad(C\in\cA_1\cup\cA_2),\qquad
 \sum_{i=1}^2\sum_{C\in\cA_i}h(C)=q-2p.
\end{equation}
If $C\in\cA_i$ and $r(C)>0$, then
\begin{equation}\label{outside}
 N_G(U(C))\subseteq(C\cap B_j)\cup(B_i\cap B_j),\qquad
 r(C)+2\le |N_G(U(C))|\le |C\cap B_j|+p.
\end{equation}
\end{lem}
\begin{proof}
If $X_i\cap B_j=\varnothing$, then $X_i\subseteq X_j$ as shown
above. Since $x_j\in X_i$ and $y_j\in Y_j$, $e_j$ leaves $X_i$.
As $X_i$ is a component of $(G-e_i)-B_i$ and $e_j\ne e_i$, we have
$y_j\in B_i$. Thus $Y_j\cap B_i\ne\varnothing$. This proves the first
assertion, and applying it to both orderings of $1,2$ gives $q\le2$.

Let $C\in\cA_i$ and choose $v\in C\cap B_j$. By Lemma~\ref{components},
$G[C]-v$ has a perfect matching $M$. Every $D\in\CC_j^0$ contained
in $C$ is odd and disjoint from $B_j$, so $v\notin D$ and some
edge of $M$ leaves $D$. Its other end lies in $(C\cap B_j)\setminus\{v\}$,
since $D$ contains neither end of $e_j$ and $N_G(D)\subseteq B_j$.
Distinct such $D$ require distinct vertices of this set. Thus
$|C\cap B_j|-1\ge r(C)$, that is, $h(C)\ge0$.

We now count the members of $\CC_j$. Those containing a vertex of
$B_i$ form $\cA_j$. Of those disjoint from $B_i$, exactly $q_j$
contain an end of $e_j$.

Each remaining member $D$ belongs to $\CC_j^0$ and is disjoint
from $B_i$. Hence $D$ lies in a unique member $C$ of $\CC_i$.
Each $C\in\cA_i$ contains exactly $r(C)$ such members $D$, since
$C$ is disjoint from $B_i$.

If $C\notin\cA_i$, then $C$ is disjoint from $B_j$, so $C$ in turn
lies in a member of $\CC_j$. Since $D\subseteq C$, that member must
be $D$. Thus $C=D$. Neither end of $e_i$ belongs to $D$
by~\eqref{cross} and~\eqref{loc}, so $D\in\CC_i^0\cap\CC_j^0$.
Conversely, for each of the $c$ common members $D$, we have $C=D$
and $C\cap B_j=\varnothing$. Therefore
\[
 |\CC_j|=|\cA_j|+q_j+\sum_{C\in\cA_i}r(C)+c.
\]
Since $\CC_i$ partitions $V(G)\setminus B_i$, the sets $C\cap B_j$
with $C\in\cA_i$ partition $B_j\setminus B_i$. Thus,
\[
 \sum_{C\in\cA_i}|C\cap B_j|=|B_j\setminus B_i|
 = |B_j|-p.
\]
Using
$|\CC_j|=|B_j|$ from Lemma~\ref{components}, we obtain
\[
 \sum_{C\in\cA_i}h(C)
 = |B_j|-p-|\cA_i|-\sum_{C\in\cA_i}r(C)
 = |\cA_j|-|\cA_i|+q_j+c-p.
\]
Adding the two equalities for $(i,j)=(1,2)$ and $(2,1)$, we obtain
\[
 0\le \sum_{i=1}^2\sum_{C\in\cA_i}h(C)=q+2c-2p.
\]
As $q\le2$, it follows that $p\le c+1$.

Suppose $c>0$ and let $A$ be the union of the $c$ common members
of $\CC_1^0$ and $\CC_2^0$. No two of them are joined by an edge of
$G$, and each has all its outside neighbors in both $B_1$ and $B_2$.
Thus $G[A]$ consists of $c$ odd components and $N_G(A)\subseteq
B_1\cap B_2$. Since $B_1$ is disjoint from $A$ and $|B_1|\ge3$,
\eqref{neighbors} gives $c+2\le |N_G(A)|\le p$, a contradiction.
Hence $c=0$, $p\le1$ and~\eqref{sum} follows.

Finally, let $C\in\cA_i$ with $r(C)>0$. Each of the $r(C)$ members
of $\CC_j^0$ in $U(C)$ has all its outside neighbors in $B_j$.
Neither end of $e_i$ lies in $U(C)$ by~\eqref{cross} and~\eqref{loc}.
Thus every edge from $U(C)$ to a vertex outside $C$ is an edge of
$G-e_i$ and has its other end in $B_i$. Therefore,
\[N_G(U(C))\subseteq(C\cap B_j)\cup(B_i\cap B_j).\]
The two sets on the right are disjoint since
$C\cap B_i=\varnothing$, giving the upper bound. For the lower bound,
$G[U(C)]$ consists of $r(C)$ odd components and all vertices of $B_j$
lie outside $U(C)$. Now apply~\eqref{neighbors}.
\end{proof}

\begin{lem}\label{compare}
Let $(e_1,x_1),(e_2,x_2)\in\mathcal P$ with $e_1\ne e_2$,
$x_1\in X_2$ and $x_2\in X_1$. Then $X_1\ne X_2$. If
$X_2\not\subseteq X_1$, then $Y_1\subsetneq X_2$ and each vertex
of $B_1\cap B_2$ has a neighbor in $X_2\setminus(X_1\cup Y_1)$.
\end{lem}
\begin{proof}
If $X_1=X_2$, then $N_{G-e_1}(X_1)\subseteq B_1$ and
$N_G(X_2)\subseteq B_2\cup\{y_2\}$. It follows that
\[
 N_{G-e_1}(X_1)\subseteq (B_1\cap B_2)\cup\{y_2\}.
\]
The right side has at most two vertices by Lemma~\ref{count}.
Since $|B_1|\ge3$ and $B_1$ is disjoint from $X_1$, this contradicts
the $3$-connectivity of $G-e_1$. Thus $X_1\ne X_2$.

We next show that $q=2$. Suppose $q\le1$. By~\eqref{sum},
$2p\le q$, so $p=0$ and the sum in~\eqref{sum} is $q$.
If $q=0$, all terms are zero. If $q=1$, we may interchange subscripts
so that one of $X_1,Y_1$, say $L$, is disjoint from $B_2$.
Then $L\subseteq X_2$. In $G-e_1$, $L$ has at least three neighbors
by $3$-connectivity, all in $B_1$. Since $B_1\cap B_2=\varnothing$,
only $e_2$ can join $L$ to $B_1\setminus X_2$. Thus
$|X_2\cap B_1|\ge2$. If $r(X_2)=0$, then $h(X_2)\ge1$ by definition.
If $r(X_2)>0$, then $|X_2\cap B_1|\ge r(X_2)+2$ by~\eqref{outside},
so again $h(X_2)\ge1$. As the sum is one, all other terms are zero.

For $C\in\cA_i$ with $h(C)=0$, we have $|C\cap B_j|=r(C)+1$.
Since $p=0$, this contradicts~\eqref{outside} unless $r(C)=0$.
Hence $|C\cap B_j|=1$. Members of $\CC_i\setminus\cA_i$ are disjoint
from $B_j$. Thus for $q=0$ or $1$ we have
\[
 |C\cap B_2|\le1\quad(C\in\CC_1),\qquad
 |D\cap B_1|\le1\quad(D\in\CC_2\setminus\{X_2\}).
\]

Let $C\in\CC_1$ and $D\in\CC_2\setminus\{X_2\}$.
Neither end of $e_1$ belongs to $D$ by~\eqref{cross} and~\eqref{loc}.
Consider an edge of $G-e_2$ with one end in $C\cap D$ and the other
end $v$ outside $C\cap D$. If $v\notin C$, then $v\in B_1$, since
the edge is not $e_1$. If $v\notin D$, then $v\in B_2$.
As $B_1\cap B_2=\varnothing$, $v$ cannot lie outside both $C$ and
$D$. Consequently
\[
 N_{G-e_2}(C\cap D)\subseteq (D\cap B_1)\cup(C\cap B_2).
\]
There are at most two vertices on the right. Since $B_2$ is disjoint
from $C\cap D$ and $|B_2|\ge3$, the $3$-connectivity of $G-e_2$
implies $C\cap D=\varnothing$.

Since the members of $\CC_1$ partition $V(G)\setminus B_1$, we have
$D\subseteq B_1$. Thus $|D|=|D\cap B_1|=1$. Consequently all components of
$(G-X_2)-B_2$ are single vertices, since $e_2$ is deleted with $X_2$.
Also $B_2$ is disjoint from $B_1$ and contains at most one vertex of
each member of $\CC_1$. An edge with both ends in $B_2$ would have
to be $e_1$, which is impossible since $x_1\in X_2$. Hence $B_2$ and
$V(G)\setminus (X_2\cup B_2)$ are independent sets. Thus $G-X_2$ is
bipartite, contrary to $(e_2,x_2)\in\mathcal P$. Hence $q=2$.

Suppose now that $X_2\not\subseteq X_1$. Then $X_2\cap B_1\ne\varnothing$,
since otherwise $X_2$ would be contained in $X_1$. By Lemma~\ref{count}, at most one of $X_i\cap B_j$ and
$Y_j\cap B_i$ is empty for each ordering of $i,j$. As $q=2$,
exactly one is empty for each ordering. Thus $Y_1\cap B_2=\varnothing$
and $Y_1\subseteq X_2$. The inclusion is proper since
$x_2\in X_1\cap X_2$ and $X_1\cap Y_1=\varnothing$.

If $p=0$, the assertion about $B_1\cap B_2$ is trivial. If $p=1$,
then $q-2p=0$, so
$h(X_2)=0$ by~\eqref{sum}. The set $Y_1$ contains neither $x_2$
nor $y_2$, as $x_2\in X_1$ and $y_2\notin X_2$. Hence any edge of
$G-e_1$ from $Y_1$ to a vertex outside $X_2$ ends in $B_2$.
All neighbors of $Y_1$ in $G-e_1$ belong to $B_1$, and there are at
least three of them by $3$-connectivity. Therefore
\[
 3\le |N_{G-e_1}(Y_1)|\le |X_2\cap B_1|+|B_1\cap B_2|
 =|X_2\cap B_1|+1.
\]
It follows that $r(X_2)=|X_2\cap B_1|-1\ge1$. By~\eqref{outside},
\[
 |X_2\cap B_1|+1=r(X_2)+2\le |N_G(U(X_2))|
 \le |X_2\cap B_1|+1.
\]
Thus,
\[
 N_G(U(X_2))=(X_2\cap B_1)\cup(B_1\cap B_2).
\]
In particular, the vertex of $B_1\cap B_2$ has a neighbor
in $U(X_2)$. Recall that $U(X_2)$
consists of members of $\CC_1^0$ contained in $X_2$, so the neighbor
lies in $X_2\setminus(X_1\cup Y_1)$.
\end{proof}

\begin{figure}[htbp]
\centering
\begin{tikzpicture}[graph]
  \draw[set] (2.1,0) ellipse (2.05 and 1.6);
  \draw[set] (4.65,0) ellipse (2.05 and 1.6);
  \node at (1.5,1.13) {$X_1$};
  \node at (4.78,1.32) {$X_2$};
  \draw[set] (1.35,-.39) ellipse (.88 and .71);
  \draw[set] (5.4,.39) ellipse (.88 and .71);
  \node at (.97,-.39) {$Y_2$};
  \node at (5.78,.39) {$Y_1$};
  \draw (3.37,.39)--(5.08,.39);
  \draw (3.37,-.39)--(1.67,-.39);
  \node at (3.79,.12) {$e_1$};
  \node at (2.96,-.12) {$e_2$};
  \node[vertex,label=above:$x_1$] at (3.37,.39){};
  \node[vertex,label=below:$x_2$] at (3.37,-.39){};
  \node[vertex,label=above:$y_1$] at (5.08,.39){};
  \node[vertex,label=below:$y_2$] at (1.67,-.39){};
  \node at (3.38,-2.03) {(a) Neither set contains the other};
\begin{scope}[xshift=9.02cm]
  \draw[set] (2.63,0) ellipse (2.86 and 1.6);
  \draw[set] (1.35,0) ellipse (1.12 and .96);
  \draw[set] (4.02,0) ellipse (1.01 and .96);
  \node at (2.58,1.21) {$X_2$};
  \node at (1.10,.54) {$X_1$};
  \node at (4.19,.5) {$Y_1$};
  \draw (1.88,.13)--node[above]{$e_1$}(3.59,.13);
  \draw (1.06,-.34)--node[pos=.80,above]{$e_2$}(-1.07,-.34);
  \node[vertex,label=below:$x_1$] at (1.88,.13){};
  \node[vertex,label=below:$y_1$] at (3.59,.13){};
  \node[vertex,label=below:$x_2$] at (1.06,-.34){};
  \node[vertex,label=below:{$y_2\in B_1$}] at (-1.07,-.34){};
  \node at (2.44,-2.03) {(b) $X_1\subsetneq X_2$};
\end{scope}
\end{tikzpicture}
\caption{The two cases of Lemma~\ref{compare} when $X_2\not\subseteq X_1$.
In both cases $Y_1\subsetneq X_2$. The proof also covers $x_1=x_2$.}
\label{fig:comparison}
\end{figure}
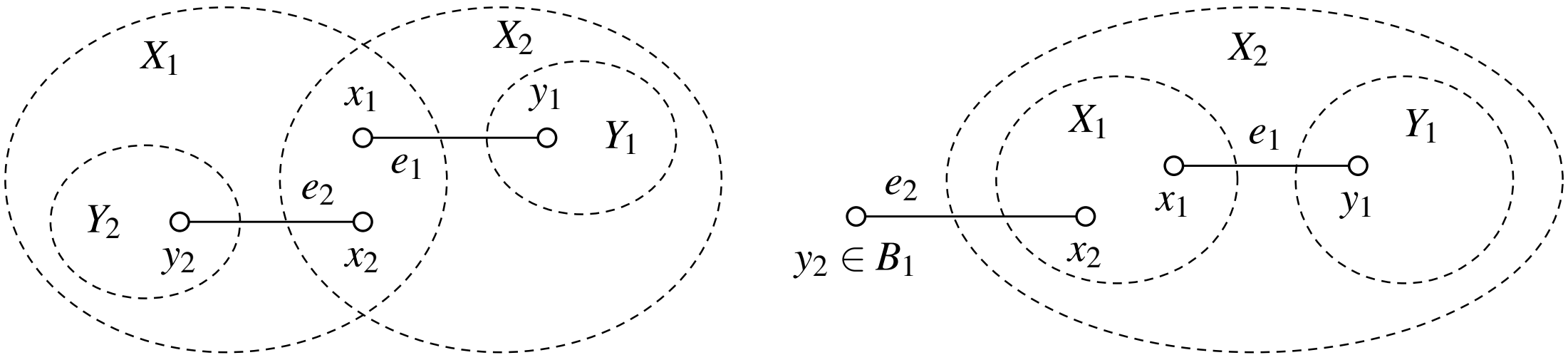

We call $(e,x)$ a pair at $x$. We say that a family
$\FF\subseteq\mathcal P$ is \emph{compatible} if one of $X_1,X_2$
contains the other whenever $(e_1,x_1),(e_2,x_2)\in\FF$ are pairs
for distinct edges satisfying~\eqref{cross}.

\begin{lem}\label{ends}
Let $G$ and $E_0$ be as in Section~\ref{sec:barriers}. Let $T$ be empty
or the vertex set of a triangle containing no edge of $E_0$. For each
$e\in E_0$ one can choose an end of $e$ outside $T$ so that the chosen
ends are pairwise distinct.
\end{lem}
\begin{proof}
For each $e\in E_0$ choose $(e,x)\in\mathcal P$ with $|X|$ as
small as possible for that edge. If the chosen pairs do not form a
compatible family, two of them satisfy~\eqref{cross} and neither
$X_1$ nor $X_2$ contains the other. Applying Lemma~\ref{compare} in
both orders gives $Y_1\subsetneq X_2$ and $Y_2\subsetneq X_1$
(see Figure~\ref{fig:comparison}(a)). Since $(e_1,x_1)$ and
$(e_2,x_2)$ belong to $\mathcal P$, these inclusions imply that
$(e_1,y_1)$ and $(e_2,y_2)$ also belong to $\mathcal P$. Our choice
of $X_1$ and $X_2$ now gives
\[
 |X_1|\le |Y_1|<|X_2|\le |Y_2|<|X_1|,\qquad\text{a contradiction.}
\]

As $\mathcal P$ is finite, we can extend the chosen pairs to a maximal
compatible family $\FF$. If $(e_1,v)$ and $(e_2,v)$ are distinct
pairs of $\FF$ at $v$, then $x_1=x_2=v\in X_1\cap X_2$. Thus one
of $X_1,X_2$ contains the other by compatibility, and the inclusion
is proper by Lemma~\ref{compare}. Hence at each vertex occurring in
$\FF$ there is a unique pair with the largest component. Retain
only this pair at that vertex.

We show that each edge still has a pair. Suppose $(e_1,x_1)\in\FF$
was discarded and $(e_2,x_2)$ was retained at $x_2=x_1$.
Then $X_1\subsetneq X_2$, so $Y_1\subsetneq X_2$ by
Lemma~\ref{compare} (see Figure~\ref{fig:comparison}(b)).
Thus $(e_1,y_1)\in\mathcal P$. We show that it was retained.

Suppose otherwise. We will show that there exists $(e_3,x_3)\in\FF$ with
$e_3\ne e_1$ such that
\begin{equation}\label{third}
 x_3\in Y_1,\qquad y_1\in X_3,\qquad X_3\not\subseteq Y_1.
\end{equation}
If $(e_1,y_1)\in\FF$, take the pair retained at $y_1$ as $(e_3,x_3)$.
Then $x_3=y_1$ and $Y_1\subsetneq X_3$, as required.
If $(e_1,y_1)\notin\FF$, maximality implies that $\FF\cup\{(e_1,y_1)\}$
is not compatible. Since $\FF$ is compatible, some $(e_3,x_3)\in\FF$
violates the condition with $(e_1,y_1)$. Thus $e_3\ne e_1$, $x_3\in Y_1$,
$y_1\in X_3$ and neither set contains the other, proving~\eqref{third}.

Neither end of $e_2$ lies in $Y_1$, since $x_2\in X_1$ and
$y_2\notin X_2$. Hence $e_3\ne e_2$. By~\eqref{third}, we may apply
Lemma~\ref{compare} to $(e_1,y_1)$ and $(e_3,x_3)$, with the roles
of $X_1,Y_1$ interchanged. It follows that $X_1\subsetneq X_3$.
The two applications of Lemma~\ref{compare}, first to $e_1,e_2$
and then to $e_1,e_3$, also show that for $i=2,3$,
\begin{equation}\label{extra}
 \text{each vertex of }B_1\cap B_i\text{ has a neighbor in }
 X_i\setminus(X_1\cup Y_1).
\end{equation}

Now $x_2\in X_1\subseteq X_3$ and $x_3\in Y_1\subseteq X_2$.
Both $(e_2,x_2)$ and $(e_3,x_3)$ belong to $\FF$. By compatibility
and Lemma~\ref{compare}, $X_i\subsetneq X_j$ for some ordering $i,j$
of $2,3$. We have $x_j\in X_i\cap(X_1\cup Y_1)$ and
$X_1\cup Y_1\subseteq X_2\subseteq X_j$. Since $y_j\notin X_j$,
the edge $e_j$ leaves both $X_i$ and $X_1\cup Y_1$. As $e_j\ne e_i$,
it is an edge of $G-e_i$ leaving $X_i$, so $y_j\in B_i$.
Likewise, $e_j\ne e_1$ and $X_1,Y_1$ are components of $(G-e_1)-B_1$,
so $y_j\in B_1$.

By~\eqref{extra}, $y_j$ has a neighbor $z\in X_i\setminus(X_1\cup Y_1)$.
Since $x_j\in X_1\cup Y_1$, we have $z\ne x_j$. But $z\in X_j$ and
$y_j\in Y_j$, so $zy_j$ and $x_jy_j$ are two distinct edges joining
$X_j$ and $Y_j$, contrary to Lemma~\ref{components}.

Thus whenever a pair is discarded, the pair at the other end of
the same edge is retained. For each edge choose one of its retained
pairs. No two of these pairs are at the same vertex, and all the
chosen vertices lie outside $T$ by the definition of $\mathcal P$.
\end{proof}

\section{Proof of Theorem~\ref{main}}\label{sec:proof}

Let $G$ be a minimal brick of order $n$ and $F$ the subgraph
induced by its vertices of degree at least four. In the next two
lemmas, $H$ is any subgraph of $F$ such that $G-e$ is not
$3$-connected for some $e\in E(H)$.

Let $e\in E(H)$ and let $Z$ be a set of at most two vertices such
that $(G-e)-Z$ is disconnected. Since $G-Z$ is connected,
$Z$ contains neither end of $e$, and adding $e$ makes $(G-e)-Z$
connected. Thus $(G-e)-Z$ has exactly two components, one containing
each end of $e$. Both have order at least two, since each end has
degree at least four in $G$ and loses at most
$1+|Z|\le3$ neighbors. If $|Z|\le1$, deleting $Z$ and one end of
$e$ would leave vertices of both components and no edge between
them, contrary to $3$-connectivity. Thus $|Z|=2$.

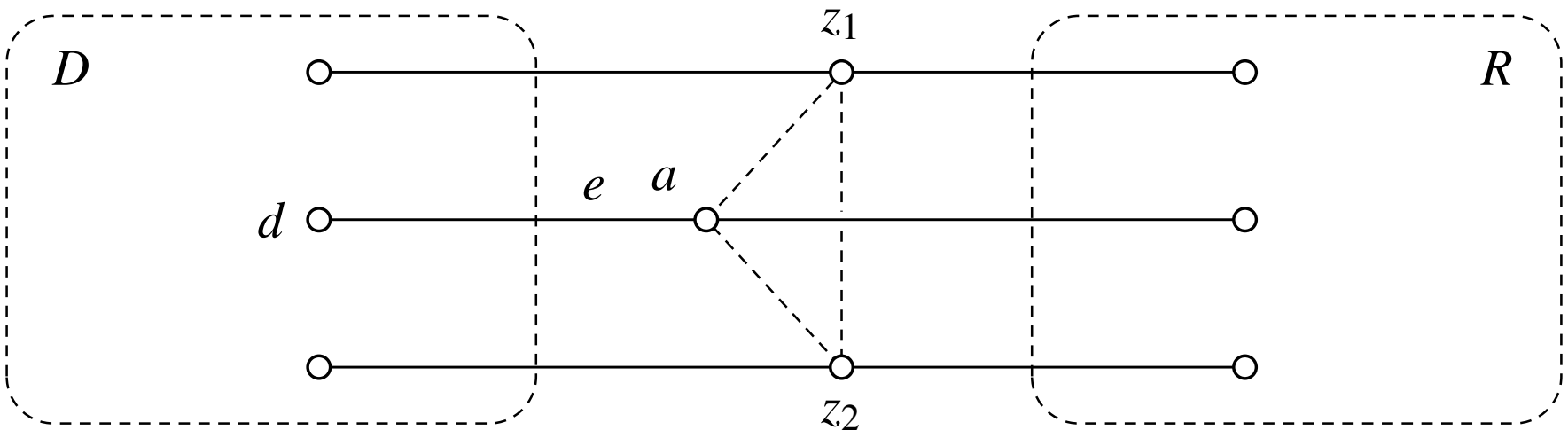
\begin{figure}[htbp]
\centering
\begin{tikzpicture}[graph]
 \draw[set,rounded corners=10pt] (-5.8,-1.52) rectangle (-1.85,1.52);
 \draw[set,rounded corners=10pt] (1.85,-1.52) rectangle (5.8,1.52);
 \node at (-5.32,1.13) {$D$};
 \node at (5.32,1.13) {$R$};
 \draw (-3.47,1.10)--(.43,1.10)--(3.44,1.10);
 \draw (-3.47,-1.10)--(.43,-1.10)--(3.44,-1.10);
 \draw[set] (.43,1.10)--(.43,-1.10)--(-.58,0)--cycle;
 \draw[white,line width=3.4pt] (.27,0)--(.59,0);
 \draw (-3.47,0)--(-.58,0)--(3.44,0);
 \node at (-1.42,.23) {$e$};
 \node[vertex,label=left:$d$] at (-3.47,0){};
 \node[vertex,label=above left:$a$] at (-.58,0){};
 \node[vertex,label=above:$z_1$] at (.43,1.10){};
 \node[vertex,label=below:$z_2$] at (.43,-1.10){};
 \foreach \x/\y in {-3.47/1.10,-3.47/-1.10,3.44/1.10,3.44/0,3.44/-1.10}
   \node[vertex] at (\x,\y){};
\end{tikzpicture}
\caption{The sets $D$, $T=\{a,z_1,z_2\}$ and $R$, where $Z=\{z_1,z_2\}$.
The dashed triangle indicates possible additions. The neighbors
shown in $D$ or in $R$ need not be distinct.}\label{separator}
\end{figure}

Among the components of $(G-e)-Z$ over all such choices of $e,Z$,
choose a component $D$ of maximum order. Fix the corresponding
$e,Z$ and write $e=da$ with $d\in D$.
Let $T=N_G(D)$ and $R=V(G)\setminus(D\cup T)$. Since $Z$ and the
other component lie outside $D$, $3$-connectivity gives $|T|\ge3$.
Since $da$ is the only edge of $G-Z$ leaving $D$,
$T\subseteq Z\cup\{a\}$ and $d$ is the only neighbor of $a$ in $D$.
Hence $T=Z\cup\{a\}$.
The other component has vertex set $R\cup\{a\}$, so $R\ne\varnothing$
(see Figure~\ref{separator}).

Let $E_0$ consist of the edges of $H$ with both ends outside $D$.
Let $G'$ be obtained from $G$ by joining each pair of nonadjacent
vertices of $T$. Then $G'$ is $3$-connected and $G'-u-v$ contains
a perfect matching of $G-u-v$ for all distinct $u,v$. Thus $G'$ is a brick.

\begin{lem}\label{outside3}
For every $f\in E_0$, the graph $G-f$ is $3$-connected.
\end{lem}
\begin{proof}
Fix $f\in E_0$. If $|W|\le2$ and $(G-f)-W$ is disconnected,
then $W\cap D\ne\varnothing$. Otherwise $G[D]$ remains connected
since $f$ has no end in $D$. As $G-W$ is connected, each component
of $(G-f)-W$ contains an end of $f$. Both ends lie outside $D$.
Thus the component containing $D$ has more than $|D|$ vertices,
contrary to the choice of $D$ since $f\in E(H)$.

For any nonempty $A\subseteq R$, the set $N_{G-f}(A)$ is disjoint
from $D$ and separates $A$ from $D$ in $G-f$. Hence
\begin{equation}\label{R}
 |N_{G-f}(A)|\ge3\qquad(\varnothing\ne A\subseteq R).
\end{equation}
Suppose that $(G-f)-W$ is disconnected for some $W$ with $|W|\le2$.
It has two components of order at least two, each containing an end
of $f$. As $|T|=3$, one of the components, say $C$, satisfies
$|C\cap T|\le1$. Every neighbor of $C\cap R$ in $G-f$ is in $C$
or in $W$, and no vertex of $R$ has a neighbor in $D$. Hence
\[
 N_{G-f}(C\cap R)\subseteq(C\cap T)\cup(W\setminus D).
\]
As $W\cap D\ne\varnothing$, the right side has at most two vertices.
Thus $C\cap R=\varnothing$ by~\eqref{R}. The end of $f$ in $C$
lies outside $D$, so $|C\cap T|=1$. Since $|C|\ge2$, $C\cap D\ne\varnothing$.

Since $f$ has no end in $D$ and no edge joins $D$ to $R$,
\[
 N_G(C\cap D)\subseteq(C\cap T)\cup(W\setminus R).
\]
The left side has at least three vertices by $3$-connectivity,
since $T$ lies outside $C\cap D$. Thus $3\le1+|W\setminus R|$,
so $W\cap R=\varnothing$. Now all of $R$ lies in the other component
of $(G-f)-W$, so no edge of $G-f$ joins $R$ to $C\cap T$. Hence
$N_{G-f}(R)\subseteq T\setminus C$, a set of two vertices, contrary
to~\eqref{R} since $R\ne\varnothing$.
\end{proof}

For $f=xy\in E_0$, $G-f$ is $3$-connected by Lemma~\ref{outside3}
and not bicritical by the minimality of $G$. Let $B=B_f$,
$\CC_f$ and $\CC_f^0$ be as in Section~\ref{sec:barriers}.
Let $B'=B\setminus D$, $b=|B\cap D|$ and $K=(G-f)-D-B'$.
Let $m$ denote the number of members of $\CC_f$ containing a vertex
of $D\cup T$. Let $J$ be obtained from $G-f$ by joining each pair of
nonadjacent vertices of $T$. If $x,y\in T$, we have added $f$ back,
so $J=G'$. Otherwise $J=G'-f$.

\begin{lem}\label{complete}
For each $f\in E_0$, the graph $G'-f$ is $3$-connected but
not bicritical. Moreover, no edge of $E_0$ has both ends in $T$.
\end{lem}
\begin{proof}
Fix $f=xy\in E_0$. We show that $B'$ is a nontrivial barrier of
$J$, which will also rule out $J=G'$.

We first prove that $|B'|\ge2$. Suppose $|B'|\le1$.
By Lemma~\ref{components}, $x,y$ lie in distinct components of
$(G-f)-B$. They remain in distinct components of $K$, since we
delete only $D\setminus B$ and $x,y\notin D$.

For each component $C$ of $K$ with $C\cap R\ne\varnothing$, we have
\[
 N_{G-f}(C\cap R)\subseteq(C\cap T)\cup B'.
\]
Any neighbor outside $C$ was deleted in forming $K$, and no vertex
of $R$ has a neighbor in $D$. Since $G-f$ is $3$-connected and $T$
is disjoint from $C\cap R$, it follows that $|C\cap T|\ge3-|B'|\ge2$.
Every other component of $K$ is contained in $T$.

If $B'\subseteq T$, then $R\subseteq V(K)$ and $R\ne\varnothing$.
A component containing a vertex of $R$ must therefore contain all
$3-|B'|$ vertices of $T\setminus B'$, leaving none for the
other components, a contradiction as $K$ contains at least
two components. Since $|B'|\le1$ and $B'\subseteq R\cup T$,
we conclude that $B'=\{w\}$ for some $w\in R$.

By Lemma~\ref{components}, $w$ has a neighbor $v$ in a member of
$\CC_f^0$. Since $v\notin B$ and $w$ has no neighbor in $D$,
$v\in V(K)$. Its component in $K$ contains neither $x$ nor $y$,
as it is contained in a member of $\CC_f^0$. Thus $K$ has at least
three components. Each contains a vertex of $T$, so each contains
exactly one and hence none of $R$. In particular, $a$ is isolated
in $K$. Since $d$ is its only neighbor in $D$, the only possible
neighbors of $a$ in $G-f$ are $d,w$, contrary to $d_{G-f}(a)\ge3$.
We have proved that $|B'|\ge2$.

We next show that $m\le b+1$. If $D\subseteq B$, the $m$ members
all contain vertices of $T$, so $m\le3\le b+1$ since $b=|D|\ge2$.
Assume that $D\setminus B\ne\varnothing$.

If some members of $\CC_f$ are contained in $D$, let $r$ be their
number and $A$ their union. They are odd by Lemma~\ref{components},
and $f$ has no end in $D$, so they are precisely the components of
$G[A]$. Since $T$ lies outside $A$, $|N_G(A)|\ge r+2$
by~\eqref{neighbors}. If no member is contained in $D$, choose a
member $C$ containing a vertex of $D\setminus B$. Let $A=C\cap D$
and $r=1$. Then $|N_G(A)|\ge3=r+2$ by $3$-connectivity.

In both cases $A$ consists of all vertices in $D$ of the $r$ chosen
members. As only $f$ joins distinct members and $f$ has no end in
$D$, no vertex of $A$ is adjacent to a vertex of any other member.
Thus every neighbor of $A$ in $D$ belongs to $B$, and all
neighbors outside $D$ belong to $T=N_G(D)$. It follows that
$N_G(A)\subseteq(B\cap D)\cup T$.

Each of the other $m-r$ members contains a vertex of $T$. This
holds by definition for those disjoint from $D$. Each of the others
is connected and has vertices both in and outside $D$, so it contains
an edge from $D$ to $T$. These members are pairwise disjoint and
therefore account for at least $m-r$ vertices of $T$ outside
$N_G(A)$. Recall that $N_G(A)\subseteq(B\cap D)\cup T$. Thus
\[
 r+2\le |N_G(A)|\le b+3-(m-r),\qquad\text{so }m\le b+1.
\]

By Lemma~\ref{components}, $|\CC_f|=|B|$, so $|B|-m$ members of
$\CC_f$ are contained in $R$. They remain odd components of $J-B'$.
To obtain $J-B'$ from $(G-f)-B$, we restore the vertices of $B\cap D$,
which have no neighbors in $R$, and add edges only within $T$.
Since $J$ contains a perfect matching of $G-f$, we have
$o(J-B')\le |B'|$ by Theorem~\ref{barrier}. Thus
\[
 |B'|-1=|B|-b-1\le |B|-m\le o(J-B')\le |B'|.
\]
Since the orders of the components of $J-B'$ sum to $n-|B'|$,
$o(J-B')$ and $n-|B'|$ have the same parity. Also $n$ is even,
as $G-f$ has a perfect matching. Thus $o(J-B')\equiv |B'|\pmod2$,
and the preceding inequalities give $o(J-B')=|B'|$.

As $|B'|\ge2$, deleting two distinct vertices of $B'$ from $J$
leaves a graph with no perfect matching by Theorem~\ref{barrier}.
Thus $J$ is not bicritical. Since $G'$ is a brick, $J\ne G'$.
It follows that at least one end of $f$ lies outside $T$ and
$J=G'-f$. By Lemma~\ref{outside3}, its spanning subgraph $G-f$ is
$3$-connected, so $G'-f$ is also $3$-connected.
\end{proof}

\Needspace{9\baselineskip}
\begin{proof}[Proof of Theorem~\ref{main}]
Let $G$ and $F$ be as in the introduction. Suppose~\eqref{target}
fails and choose a subgraph $H$ of $F$ of minimum order such that
$|E(H)|>|V(H)|$. If $d_H(v)\le1$ for some $v\in V(H)$, then
\[
 |E(H-v)|\ge |E(H)|-1>|V(H)|-1=|V(H-v)|,
\]
contrary to the choice of $H$. Thus $d_H(v)\ge2$ for every $v\in V(H)$.

If $G-e$ is $3$-connected for every $e\in E(H)$, the minimality of
$G$ implies that none of these graphs is bicritical. By
Lemma~\ref{ends} with $E_0=E(H)$ and $T=\varnothing$, we may choose
a distinct end for each edge of $H$. All these ends belong to $V(H)$,
contrary to $|E(H)|>|V(H)|$.

Hence $G-e$ is not $3$-connected for some $e\in E(H)$. Choose
$e=da$, $Z$ and $D$ with $|D|$ maximum as above, and let
$T,R,E_0$ and $G'$ be as defined there. The graph $G'$ is a brick
and $G'[T]$ is a triangle. By Lemma~\ref{complete}, no edge of this
triangle belongs to $E_0$, and $G'-f$ is $3$-connected but not
bicritical for each $f\in E_0$. Lemma~\ref{ends} applied to $G'$ gives
distinct ends outside $T$ for the edges of $E_0$. These edges belong
to $H$ and have no end in $D$, so the chosen ends all lie in
$V(H)\cap R$. Hence $|E_0|\le |V(H)\cap R|$.

Each vertex of $H$ in $R$ is incident with at least two edges of
$E_0$, since it has degree at least two in $H$ and no neighbor in
$D$. Also $a\in V(H)\cap T$ since $ad\in E(H)$. As $d_H(a)\ge2$
and $ad$ is its only edge into $D$, at least one edge of $E_0$ is
incident with $a$. Counting the ends of the edges of $E_0$ gives
\[
 2|V(H)\cap R|+1\le 2|E_0|\le 2|V(H)\cap R|,
\]
a contradiction. This proves~\eqref{target} and hence the theorem.
\end{proof}

\section*{Declaration on the use of AI}
The authors used AI tools to assist in discussing proof
strategies, checking proofs, and improving the exposition. The
authors take full responsibility for the mathematical arguments,
results, and conclusions, all of which were carefully reviewed
and verified by them.

\Needspace{7\baselineskip}


\begin{thebibliography}{99}
\setlength{\itemsep}{3pt}
\setlength{\parskip}{0pt}
\bibitem{BM08}
J.~A. Bondy and U.~S.~R. Murty,
\doi{10.1007/978-1-84628-970-5}{\emph{Graph Theory}},
Graduate Texts in Mathematics, vol.~244, Springer, London, 2008.
\bibitem{BS1419}
H.~Bruhn and M.~Stein, \doi{10.1016/j.ejc.2013.06.045}{Minimal bricks
have many vertices of small degree}, \emph{European J. Combin.}
\textbf{36} (2014), 261--269.
\bibitem{CLM0630}
M.~H. de Carvalho, C.~L. Lucchesi and U.~S.~R. Murty,
\doi{10.1016/j.disc.2005.12.032}{How to build a brick},
\emph{Discrete Math.} \textbf{306} (2006), 2383--2410.
\bibitem{CM26}
G.~Chen and Y.~Ma, Claw-free minimal bricks, preprint, 2026,
\href{https://arxiv.org/abs/2611.13439}{arXiv:2611.13439}.
\bibitem{F2522}
X.~Feng, \doi{10.1002/jgt.23175}{On a Norine--Thomas conjecture concerning minimal bricks},
\emph{J. Graph Theory} \textbf{108} (2025), 162--172.
\bibitem{hl}
X.~He and F.~Lu, \doi{10.1016/j.disc.2023.113746}{The cubic vertices of solid minimal bricks},
\emph{Discrete Math.} \textbf{347} (2024), 113746.
\bibitem{LZL}
F.~Lin, L.~Zhang and F.~Lu, \doi{10.1002/jgt.21747}{The cubic vertices of minimal bricks},
\emph{J. Graph Theory} \textbf{76} (2014), 20--33.
\bibitem{LP}
L.~Lov\'asz and M.~D. Plummer, \emph{Matching Theory},
North-Holland Mathematics Studies, vol.~121, North-Holland, Amsterdam, 1986.
\bibitem{LM}
C.~L. Lucchesi and U.~S.~R. Murty,
\doi{10.1007/978-3-031-47504-7}{\emph{Perfect Matchings: A Theory of Matching
Covered Graphs}},
Algorithms and Computation in Mathematics, vol.~31, Springer, Cham, 2024.
\bibitem{NT06}
S.~Norine and R.~Thomas, \doi{10.1016/j.jctb.2005.10.005}{Minimal bricks},
\emph{J. Combin. Theory Ser. B} \textbf{96} (2006), 505--513.
\end{thebibliography}
\end{document}